\documentclass[10pt]{article}
\usepackage{arxiv}
\usepackage[T1]{fontenc}
\usepackage{lmodern}
\usepackage{tocloft}
\usepackage{tikz}
\usepackage{pgfplots}
\usepgfplotslibrary{groupplots}
\pgfplotsset{compat=1.18}
\usepackage{setspace}
\usepackage{amsmath,amssymb,amsthm,mathtools}
\usepackage{enumitem}
\usepackage{natbib}% colors
\usepackage[colorlinks=true,linkcolor=blue,citecolor=blue,urlcolor=blue]{hyperref}
\newcommand{\R}{\mathbb{R}}
\DeclareMathOperator{\argmin}{argmin}
\DeclareMathOperator{\sgn}{sgn}
\newtheorem{theorem}{Theorem}[section]

\newtheorem{lemma}[theorem]{Lemma}
\newtheorem{corollary}[theorem]{Corollary}
\theoremstyle{definition}

\newtheorem{remark}[theorem]{Remark}
\numberwithin{equation}{section}

\title{The Sharp Damping Threshold for Point Convergence of Nesterov Flow}
\author{}
\date{}

\begin{document}
\author{%
  Peyman Morteza\\
  Department of Computer Sciences\\
  University of Wisconsin--Madison\\
\texttt{peyman@cs.wisc.edu}
}
\date{\mbox{}}
\maketitle

\begin{abstract}
Point convergence of the Nesterov flow for $\alpha>3$ was previously established in \cite{Attouch2018}. The critical case $\alpha=3$ was recently settled in \cite{JangRyu2026}. For every $0<\alpha<3$,  we construct a continuously differentiable, globally Lipschitz convex objective with a nonempty set of minimizers for which the Nesterov trajectory escapes to infinity while its objective value converges to the minimum. This resolves the remaining open regime $1\leq\alpha<3$ of this longstanding question. \footnote{The author developed the idea behind the construction, as explained
in Section~\ref{sec:intro}.
The technical proofs were developed with the assistance of Astra
(OpenAI) and were carefully reviewed and refined
by the author. The author takes full responsibility for the content and correctness
of this paper.}
\end{abstract}
\setcounter{tocdepth}{1}
\setlength{\cftbeforesecskip}{0.6em}
{
\begingroup
\setstretch{0.9}   
\vspace{-1mm}
\section{Introduction}
\label{sec:intro}
A Nesterov trajectory with damping parameter $\alpha>0$
is a solution of the following differential equation:
\begin{equation*}
 \ddot X(t)+\frac{\alpha}{t}\dot X(t)+\nabla f(X(t))=0,
 \qquad t>0,
 \qquad X(0)=x_0,\quad \dot X(0)=0.
\end{equation*}
A \emph{regular solution} is a trajectory
$X\in C^1([0,\infty);\R^2)\cap C^2((0,\infty);\R^2)$
that satisfies the above differential equation for $t>0$
and the prescribed initial conditions.
A fundamental question concerning the generalized Nesterov flow
is for which values of the damping parameter $\alpha$ point
convergence to a minimizer is guaranteed for differentiable
convex objectives with a nonempty set of minimizers.
While point convergence of the Nesterov flow for $\alpha>3$
was previously established in \cite{Attouch2018}, the critical
case $\alpha=3$ was recently settled in \cite{JangRyu2026}.
The corresponding discrete-time convergence was also established
in \cite{JangRyu2026,BotFadiliNguyen2025}.

In this paper, we investigate the subcritical regime $0<\alpha<3$
and demonstrate that point convergence cannot, in general, be
guaranteed. Specifically, for each value of $0<\alpha<3$, we give
an explicit convex potential defined on $\mathbb{R}^{2}$ for which
the objective value along the Nesterov trajectory converges to the
minimum while the trajectory itself escapes to infinity
(see Corollary~\ref{cor:all-subcritical}). This answers the remaining case of this open
question (see \cite{AttouchChbaniRiahi2019,JangRyu2026}).

Our main result (see Theorem~\ref{thm:main}) provides much more,
which we explain next. The starting idea is to consider an objective
function of the form $f(x,y)=N_p(x,y)$, where $N_p$ is the standard
$p$-norm, with two modifications. First, we smooth out the objective
near the origin, since $N_p$ is not differentiable at the origin.
Second, we subtract the linear function $x$ from the objective.
This creates an unbounded set of minimizers along the positive
$x$-axis while preserving convexity and retaining the geometry
of the $p$-norm away from the origin.

Our main theorem then establishes that for each exponent
$1<p\leq 2$, there is a critical threshold for the damping
parameter $\alpha$, given by
\[
    \alpha_p:=1+\frac{2}{p}.
\]
For values of $\alpha$ above this threshold, the Nesterov trajectory,
initialized at $(2,1)$ with zero initial velocity, converges to a
minimizer, whereas for values of $\alpha$ at or below this threshold,
the trajectory escapes to infinity. This shows that the interplay
between the exponent $p$ and the damping parameter $\alpha$ plays
a key role in determining the long-time behavior of the Nesterov flow.

We close the introduction with an outline of the rest of the paper.
In Section~\ref{sec:obj}, we describe the construction of the family
of objective functions for $1<p\leq 2$.
In Section~\ref{sec:geometry}, we establish the basic properties of
these objectives and prove the existence and uniqueness of the
associated Nesterov trajectories.
Finally, in Section~\ref{sec:escape}, we complete the proof of the
main theorem.
\section{Construction of Objective Functions and Main Result}
\label{sec:obj}
Throughout the rest of this paper, we consider $\mathbb{R}^2$ as the optimization
domain. A Nesterov trajectory with damping parameter $\alpha>0$
is a solution of the following differential equation:
\begin{equation}\label{eq:ode}
 \ddot X(t)+\frac{\alpha}{t}\dot X(t)+\nabla f(X(t))=0,
 \qquad t>0,
 \qquad X(0)=(2,1),\quad \dot X(0)=0,
\end{equation}
where $\alpha>0$.
A \emph{regular solution} is a trajectory
$X\in C^1([0,\infty);\R^2)\cap C^2((0,\infty);\R^2)$
that satisfies the above differential equation for $t>0$
and the prescribed initial conditions.
\begin{figure}[t]
\centering
\begin{tikzpicture}
\pgfplotsset{compat=1.18}

% A concrete illustrative phi:
%   phi(r)=0.7                      for 0 <= r <= 0.4
%   phi(r)=quartic transition       for 0.4 < r < 1
%   phi(r)=r                        for r >= 1
%
% This is convex, nondecreasing, constant near 0, and agrees with r for r>=1.

\pgfmathdeclarefunction{phiex}{1}{%
  \pgfmathparse{
    (#1 <= 0.4) ? 0.7 :
    ((#1 < 1) ?
      (-125/54*(#1)^4 + 175/27*(#1)^3 - 50/9*(#1)^2 + 52/27*(#1) + 25/54)
      :
      (#1))
  }%
}

\pgfmathdeclarefunction{ftwo}{2}{%
  \pgfmathparse{phiex(sqrt((#1)^2 + (#2)^2)) - (#1)}%
}

\begin{axis}[
    width=0.62\textwidth,
    height=0.48\textwidth,
    axis equal image,
    view={0}{90},
    xmin=-2, xmax=3,
    ymin=-2.2, ymax=2.2,
    xlabel={$x$},
    ylabel={$y$},
    colorbar,
    point meta min=0,
    point meta max=5,
    colormap/viridis,
]

% Heat map
\addplot3[
    surf,
    shader=interp,
    domain=-2:3,
    y domain=-2.2:2.2,
    samples=70,
]
{ftwo(x,y)};

% Minimizer ray {(x,0): x >= 1}
\addplot[
    very thick,
    white,
    domain=1:3,
    samples=2,
]
({x},{0});

\node[white, anchor=south west] at (axis cs:-0.45,0.08)
{\small $\arg\min f_2=\{(x,0):x\ge1\}$};

% Optional guide line at x=1
\draw[white, dotted, line width=0.6pt] (axis cs:1,-2.2) -- (axis cs:1,2.2);

\end{axis}
\end{tikzpicture}
\caption{Heat map of a representative objective $f_2(x,y)=\phi(\sqrt{x^2+y^2})-x$.}
\label{fig:heatmap-f2}
\end{figure}
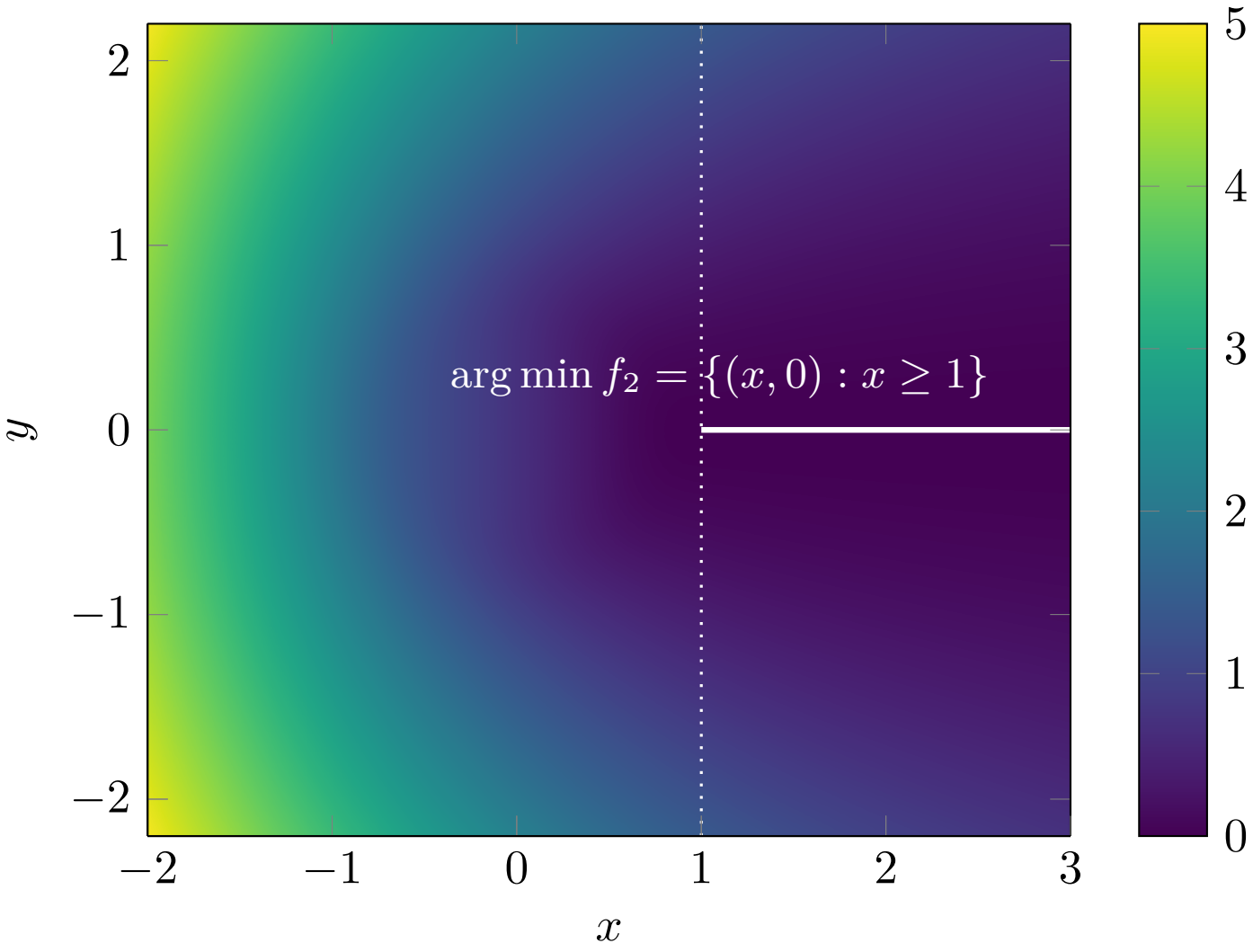
We begin by explaining the construction of the proposed family of objective functions. Intuitively, we start with the $p$-norm, smooth it near the origin, and then subtract the linear function $x$ to obtain an unbounded set of minimizers along the positive $x$-axis. Specifically, choose a smooth nondecreasing function
$\eta:[0,\infty)\to[0,1]$ such that
\[
\eta(r)=
\begin{cases}
0, & 0\le r\le \frac12,\\
\text{a value in }(0,1), & \frac12<r<1,\\
1, & r\ge1.
\end{cases}
\]
For example, with
\[
 \vartheta(s)=
 \begin{cases}
  e^{-1/s},&s>0,\\
  0,&s\le0,
 \end{cases}
 \qquad
 \eta(r)=
 \frac{\vartheta(r-\tfrac12)}
      {\vartheta(r-\tfrac12)+\vartheta(1-r)},
\]
all these properties hold.
Define
\begin{equation}\label{eq:phi}
 \phi(r)=1+\int_1^r\eta(s)\,ds,\qquad r\ge0.
\end{equation}
Then $\phi$ is smooth, convex, and nondecreasing, is constant near
zero, and satisfies
\begin{equation}\label{eq:phi-properties}
\begin{cases}
\phi(r)=r, & r\ge 1,\\
\phi(r)>r, & 0\le r<1.
\end{cases}
\end{equation}
For $1<p\le2$, set
\begin{equation}\label{eq:objective}
 N_p(x,y)=\bigl(|x|^p+|y|^p\bigr)^{1/p},
 \qquad
 f_p(x,y)=\phi(N_p(x,y))-x.
\end{equation}

Note that $N_p$ is not differentiable at the origin. The role of $\phi$ is to ensure that $\phi(N_p(x,y))$ has the same behavior as $N_p$ away from the origin but is smoothed out near the origin and subtracting $x$ creates an unbounded set of minimizers along the positive $x$-axis. Figure \ref{fig:heatmap-f2} illustrates this for $f_{2}$. Having defined the objective function \(f_p\), \(1<p\leq 2\), we present our main result below.

\begin{theorem}\label{thm:main}
Fix $1<p\le2$ and let $f_p$ be given by \eqref{eq:objective}.
Then $f_p$ is convex, belongs to $C^1(\R^2)$, and is globally
Lipschitz. Its minimum and minimizer set are given by
\[
 \min_{\R^2}f_p=0,\qquad
 \argmin f_p=\{(x,0):x\ge1\}.
\]
For every $\alpha>0$, the Nesterov ODE \eqref{eq:ode} with
$f=f_p$ and initial conditions $X(0)=(2,1)$ and
$\dot X(0)=0$ admits a unique global regular solution
$X(t)=(x(t),y(t))$ satisfying
\[
 \lim_{t\to\infty} f_p(X(t))=\min_{\R^2}f_p.
\]
Moreover, the trajectory exhibits the following two regimes:
\begin{align}
 0<\alpha\le1+\frac2p
 &\quad\Longrightarrow\quad
 x(t)\longrightarrow+\infty,
 \label{eq:escape}\\
 \alpha>1+\frac2p
 &\quad\Longrightarrow\quad
 X(t)\longrightarrow (U_{\alpha,p},0)
 \quad\text{for some }U_{\alpha,p}\in[2,\infty).
 \label{eq:convergence}
\end{align}
Furthermore, if $p=2$, then $f_2\in C^\infty(\R^2)$ and
$\nabla f_2$ is globally Lipschitz.
\end{theorem}

The following corollary of Theorem~\ref{thm:main} provides a negative answer to the remaining open question concerning point convergence (see Section~4.3 of \cite{JangRyu2026}).
\begin{corollary}
\label{cor:all-subcritical}
For each fixed $0<\alpha<3$, there exists a globally Lipschitz
convex function $f\in C^1(\R^2)$ with $\argmin f\ne\varnothing$
such that the unique global regular solution of the Nesterov ODE \eqref{eq:ode} with objective $f$ satisfies $\|X(t)\|\to\infty$.
For $0<\alpha\le2$, the objective can additionally be chosen
$C^\infty$ with globally Lipschitz gradient.
\end{corollary}

\begin{proof}
For $0<\alpha\le2$, choose $p=2$, and for $2<\alpha<3$,
choose $p=\frac{2}{\alpha-1}\in(1,2)$.
In both cases, $\alpha\le 1+2/p$, so by
Theorem~\ref{thm:main}, $x(t)\to+\infty$ for the
corresponding objective $f_p$. Hence $\|X(t)\|\to\infty$.
\end{proof}

\section{Properties of the Objectives and Well-Posedness of the Flow}
\label{sec:geometry}
The following lemma establishes the basic properties of the class
of objective functions \eqref{eq:objective} that we constructed
in Section~\ref{sec:obj}.
\begin{lemma}
\label{lem:geometry}
For $1<p\le2$, the objective function \eqref{eq:objective} has all the convexity, minimizer, and regularity properties stated in Theorem~\ref{thm:main}. In addition,
\begin{equation}\label{eq:fu-sign}
 \partial_x f_p(x,y)\le0
 \qquad\text{for all }(x,y)\in\R^2.
\end{equation}
\end{lemma}
\begin{proof}
$N_p$ is a convex norm and is $C^1$ away from the origin.
Since $\phi$ is convex and nondecreasing, $\phi\circ N_p$ is
convex which implies that $f_p$ is convex. Next, near the origin, $\phi(N_p)$ is constant, so $f_p$ is differentiable at the origin which implies that $f_p\in C^1(\R^2)$. Next, for $(x,y)\ne(0,0)$,
\[
 \nabla N_p(x,y)=
 \frac{(\sgn(x)|x|^{p-1},\,\sgn(y)|y|^{p-1})}
      {N_p(x,y)^{p-1}}.
\]
Each component has absolute value at most one. Moreover,
$0\le\phi'\le1$,  which implies that the gradient of $f_p$ is globally bounded.
Therefore $f_p$ is globally Lipschitz. By \eqref{eq:phi-properties},
\[
 f_p(x,y)\ge N_p(x,y)-x\ge0.
\]
Equality happens when both $N_p(x,y)=x$ and $\phi(N_p)=N_p$.
The first condition is equivalent to $y=0$ and $x\ge0$. The second condition requires $x\ge1$. Therefore
$\min_{\R^2}f_p=0, \argmin f_p=\{(x,0):x\ge1\}$.
Next, for nonzero $(x,y)$,
\[
 \partial_x f_p
 =
 \phi'(N_p)\frac{\sgn(x)|x|^{p-1}}{N_p^{p-1}}-1
 \le0.
\]
At the origin, $f_p$ is locally constant minus $x$,
so above holds there. When $p=2$, the Euclidean norm is smooth away from the origin which gives $f_2\in C^\infty$.
For $r=\sqrt{x^2+y^2}>0$ and
$\xi=(x,y)/r$, its Hessian is
\[
 \nabla^2 f_2
 =
 \eta'(r)\xi\xi^\top+
 \frac{\eta(r)}{r}(I-\xi\xi^\top).
\]
The right hand side terms both vanish for $r<1/2$. For $r\ge 1/2$ both terms are
uniformly bounded because $\eta'$ has compact support and
$\eta(r)/r\le2$. Hence $\nabla f_2$ is globally Lipschitz. 

\end{proof}

\begin{remark}
Note that for $1<p<2$, the gradient of $f_p$ is not locally
Lipschitz along the minimizer ray. If $1<p<2$ and $U\ge1$, then for $h\ne0$,
\[
 \partial_y f_p(U,h)
 =
 \frac{|h|^{p-2}h}
      {(U^p+|h|^p)^{(p-1)/p}},
 \qquad
 \partial_y f_p(U,0)=0.
\]
Consequently,
\[
 \frac{|\partial_y f_p(U,h)-\partial_y f_p(U,0)|}{|h|}
 =
 \frac{|h|^{p-2}}
      {(U^p+|h|^p)^{(p-1)/p}}
 \longrightarrow+\infty.
\]
Thus the gradient is not locally Lipschitz there.
It would therefore be
interesting to investigate whether a similar construction
is possible for $2<\alpha<3$ in the class of convex objectives
with globally Lipschitz gradients.
\end{remark}
We next establish existence and the identities used to handle
uniqueness at the points where the gradient is not locally Lipschitz.
\begin{lemma}\label{lem:existence}
For every $\alpha>0$, there exists a global regular solution of
\eqref{eq:ode} with $f=f_p$.
Every such solution satisfies
\begin{equation}\label{eq:monotone-u}
 x'(t)\ge0,\qquad x(t)\ge2.
\end{equation}
Along any such solution, define
\begin{equation}\label{eq:notation}
 \begin{gathered}
 N(t)=N_p(x(t),y(t)),\qquad F(t)=N(t)-x(t),\\
 \sigma(t)=\frac{x(t)}{N(t)},\qquad
A(t):=-\partial_x f_p(X(t))=1-\sigma(t)^{p-1},\qquad
 G(t):=\partial_y f_p(X(t))=\frac{|y(t)|^{p-2}y(t)}{N(t)^{p-1}},
 \end{gathered}
\end{equation}
where the numerator in $G$ is defined to be zero when $y=0$.
Then
\begin{equation}\label{eq:coordinates}
 x''+\frac{\alpha}{t}x'=A,\qquad
 y''+\frac{\alpha}{t}y'=-G,
\end{equation}
and
\begin{equation}\label{eq:energy}
 E=\frac12(x'^2+y'^2)+F,\qquad
 E'=-\frac{\alpha}{t}(x'^2+y'^2).
\end{equation}
In particular, with
$E_0=(2^p+1)^{1/p}-2>0$,
\begin{equation}\label{eq:energy-bounds}
 0\le F(t)\le E(t)\le E_0,\qquad
 |x'(t)|,|y'(t)|\le\sqrt{2E_0}.
\end{equation}
\end{lemma}

\begin{proof}
The proof is standard, and we recall only the details needed here. See, for example, \cite{SuBoydCandes2016,MortezaWright2026} for related existence arguments. Near $X_0=(2,1)$, the objective is smooth.
The singular initial-value problem is equivalent locally to
the Volterra equation
\begin{equation}\label{eq:volterra}
 X(t)=X_0-\int_0^t r^{-\alpha}
                  \int_0^r s^\alpha\nabla f_p(X(s))\,ds\,dr.
\end{equation}
Differentiating \eqref{eq:volterra} gives
\begin{equation}\label{eq:momentum}
 X'(t)=-t^{-\alpha}
            \int_0^t s^\alpha\nabla f_p(X(s))\,ds.
\end{equation}
Conversely, multiplying the ODE by $t^\alpha$ and using the
regular initial condition gives \eqref{eq:momentum}. Choose a closed ball around $X_0$ contained in a region where
$\nabla f_p$ is Lipschitz, with Lipschitz constant $L$.
On continuous paths taking values in this ball, the right-hand side
of \eqref{eq:volterra} defines an operator $\mathcal T$ satisfying
\[
 \|\mathcal TX-\mathcal TZ\|_\infty
 \le
 \frac{LT^2}{2(\alpha+1)}
 \|X-Z\|_\infty.
\]
Assume $\|\nabla f_p\|\le B$ on this ball and let \(R>0\) be the radius of this ball, then
\[
 \|\mathcal TX-X_0\|_\infty
 \le\frac{BT^2}{2(\alpha+1)}.
\]
Choose \(T>0\) sufficiently small that
\[
\frac{LT^2}{2(\alpha+1)}<1,
\qquad
\frac{BT^2}{2(\alpha+1)}\le R.
\]
Then \(\mathcal T\) maps the closed set of continuous paths taking values in the ball into itself and is a contraction. Its unique fixed point gives the local regular solution. Next, it follows from \eqref{eq:momentum} that
$X'(t)=O(t)$, which gives $X'(0)=0$.
Differentiating \eqref{eq:momentum} for $t>0$
recovers the ODE. To obtain continuation of the
solution, we define $V=X'$ and rewrite the ODE
as the first-order system
\[
 \begin{cases}
 X'=V,\\
 V'=-\dfrac{\alpha}{t}V-\nabla f_p(X).
 \end{cases}
\]
Since $f_p\in C^1(\mathbb R^2)$, the right-hand side
of this system is continuous for $t>0$.
Thus, by Peano's existence theorem, local continuations
exist from any positive time.
To establish global existence, suppose that a maximal
continuation has a finite endpoint $T_*>0$.
Since $\nabla f_p$ is globally bounded by some constant
$B_p$, equation \eqref{eq:momentum} gives
\[
 \|X'(t)\|\le\frac{B_p t}{\alpha+1},\qquad
 \|X(t)-X_0\|\le\frac{B_p t^2}{2(\alpha+1)}.
\]
Moreover, the ODE gives
\[
 \|X''(t)\|
 \le\frac{\alpha}{t}\|X'(t)\|+B_p
 \le\frac{\alpha B_p}{\alpha+1}+B_p.
\]
Thus both $X$ and $X'$ are Lipschitz continuous on
$[0,T_*)$ and have finite limits as $t\to T_*^-$.
Since the vector field of the system is
continuous at positive times, the solution can be
continued beyond $T_*$, contradicting maximality.
This shows a global regular solution exists. Next, by \eqref{eq:fu-sign} and \eqref{eq:momentum}, $x'\ge0$.
Hence $x\ge2$, so $N_p\ge2$ and $\phi(N_p)=N_p$
throughout the trajectory. This proves \eqref{eq:coordinates}. The energy identity follows by taking the inner product
of the ODE with $X'$ (see, e.g.,
\cite{SuBoydCandes2016,AttouchChbaniRiahi2019}).
Integrating from a positive time and then letting that
time tend to zero proves \eqref{eq:energy-bounds}.
\end{proof}
\begin{remark}
Lemma~\ref{lem:existence} shows that for every $\alpha>0$
and $1<p\le2$, when we start the Nesterov flow from $(2,1)$,
the trajectory never moves backward in the $x$-direction.
Provided the objective values converge to the minimum (see Theorem \ref{thm:main}),
this leaves two possible long-time behaviors: either the
trajectory converges to a point on the positive $x$-axis
or it escapes to infinity. Our main result
(Theorem~\ref{thm:main}) shows that both scenarios can
occur, depending on the interplay between $\alpha$ and $p$.
\end{remark}
For later use, we establish the following elementary comparisons:
\begin{equation}\label{eq:basic-comparisons}
 \frac{p-1}{N}F\le A\le\frac FN\le\frac Fx.
\end{equation}
Indeed, for $0<s\le1$,
\[
 (p-1)(1-s)\le1-s^{p-1}\le1-s,
\]
which follows from the concavity of $s^{p-1}$ and the
inequality $s^{p-1}\ge s$. The desired comparisons follow
by taking $s=\sigma$.
\begin{lemma}\label{lem:unique}
Along every regular solution, the transverse energy
\[
 e(t)=\frac12y'(t)^2+F(t)
\]
is strictly positive at every finite time.
Every zero of $y$ at a positive time has $y'\ne0$.
The global regular solution is unique.
\end{lemma}

\begin{proof}
Differentiating $e(t)$ gives $e'=y'y''+F'$. Since $F(t)=f_p(X(t))$, by the chain rule we obtain
$$
 F'=\partial_x f_p(X(t))x'
    +\partial_y f_p(X(t))y'
    =-Ax'+Gy'.
$$
Substituting above and
$y''=-\frac{\alpha}{t}y'-G$ from
\eqref{eq:coordinates}, we obtain
\begin{equation}\label{eq:transverse-energy}
 e'=-\frac{\alpha}{t}y'^2-Ax'.
\end{equation}
Next, we have
\[
 e'\ge-\left(\frac{2\alpha}{t}+\frac{x'}x\right)e,
\]
where we used $x'\ge0$, $A\le F/x$, $y'^2\le2e$, and $F\le e$. Next, for $0<t_0\le t<\infty$, integration gives
\begin{equation}\label{eq:positive-energy}
 e(t)\ge
 e(t_0)\left(\frac{t_0}{t}\right)^{2\alpha}
 \frac{x(t_0)}{x(t)}.
\end{equation}
Since $e(0)=E_0>0$, this proves $e(t)>0$ for every finite time. Next, we show every zero of $y$ at positive time has non-zero derivative. If $y(t_*)=0$, then $F(t_*)=0$, so
$y'(t_*)^2/2=e(t_*)>0$ which implies $y'(t_*)\neq 0$. Next, for uniqueness of the solution, first note that the solution is already unique near $t=0$ by the fixed point argument from Lemma \ref{lem:existence}. So it only remains to show local uniqueness at every positive time. Writing $w=x'$ and $v=y'$, we express
\eqref{eq:coordinates} as the first-order system
\begin{align*}
 x'&=w, & y'&=v,\\
 w'&=-\frac{\alpha}{t}w+A(x,y),&
 v'&=-\frac{\alpha}{t}v-G(x,y).
\end{align*}
At any positive time with $y\ne0$, the right-hand side
is smooth in a neighborhood of the current state, since
$x\ge2$. Thus local uniqueness follows from the standard
ODE uniqueness theorem. Next, for points where $y=0$, first note that for
$1<p<2$, the function $G(x,y)$ is not locally Lipschitz
with respect to $y$ so the previous argument does not work directly. However, as proved
above, at any positive time $t_*$ with $y(t_*)=0$, we have
$y'(t_*)\ne0$. By the inverse function theorem, the map
$t\mapsto y(t)$ is locally invertible around $t_*$.
We then work with $\xi=y(t)$ as the independent
variable and regard $t,x,w,v$ as functions of $\xi$. Since $d\xi/dt=v$, the chain rule gives $\frac{d}{d\xi}=\frac{1}{v}\frac{d}{dt}$. Applying this to the above system, we obtain
\begin{align*}
 \frac{dt}{d\xi}&=\frac1v,&
 \frac{dx}{d\xi}&=\frac wv,\\
 \frac{dw}{d\xi}
 &=\frac{-\alpha w/t+A(x,\xi)}v,&
 \frac{dv}{d\xi}
 &=-\frac{\alpha}{t}-\frac{G(x,\xi)}v.
\end{align*}

Next, on a sufficiently small neighborhood, $t$ and $x$ remain positive and $|v|$ is bounded away from zero. Therefore, the right-hand
side of the above system is continuous in $\xi$
and has bounded derivatives with respect to $(t,x,w,v)$,
uniformly for $\xi$ in a small interval around zero and is therefore locally Lipschitz. The standard uniqueness theorem for nonautonomous ODEs
now implies that the transformed system with initial data
$$
 (t,x,w,v)\big|_{\xi=0}
 =
 (t_*,x(t_*),x'(t_*),y'(t_*)),
$$
has a unique local solution. Since $dt/d\xi=1/v\ne0$, we can invert the change of
variables to recover a unique solution of the original
system near $t_*$.
\end{proof}
\begin{lemma}\label{lem:displacement}
For $\alpha>1$, the monotone limit
$x_\infty=\lim_{t\to\infty}x(t)\in[2,\infty]$ satisfies
\begin{equation}\label{eq:displacement}
 x_\infty-2
 =
 \frac1{\alpha-1}\int_0^\infty tA(t)\,dt,
\end{equation}
as an identity of extended nonnegative integrals.
\end{lemma}

\begin{proof}
The first equation in \eqref{eq:coordinates} and the regular
initial condition give
\[
 x'(t)=t^{-\alpha}\int_0^t s^\alpha A(s)\,ds.
\]
Since $A\ge0$, Tonelli's theorem gives
\begin{align*}
 x_\infty-2
 &=
 \int_0^\infty t^{-\alpha}
       \int_0^t s^\alpha A(s)\,ds\,dt\\
 &=
 \int_0^\infty s^\alpha A(s)
       \int_s^\infty t^{-\alpha}\,dt\,ds\\
 &=
 \frac1{\alpha-1}\int_0^\infty sA(s)\,ds.
\end{align*}
\end{proof}
Next, we introduce the continuous function
\begin{equation}\label{eq:rho}
 \rho_p(s)=
 \begin{cases}
  \dfrac{1-s^p}{1-s},&0<s<1,\\[2mm]
  p,&s=1.
 \end{cases}
\end{equation}
Since $|y|^p=N^p-x^p$, we have
\begin{equation}\label{eq:rho-comparisons}
 yG=\rho_p(\sigma)F,
 \qquad 1\le\rho_p(\sigma)\le p.
\end{equation}
The bounds for $\rho_p$ follow from $s^p\le s$ and
$s^p\ge1+p(s-1)$.

When $x(t)$ remains bounded, the trajectory continues to move
forward in the $x$-direction, while we expect the transverse
oscillations in the $y$-direction to diminish as the trajectory
approaches a limiting point on the $x$-axis. The following lemma
quantifies this behavior through several integrability estimates.
\begin{lemma}
\label{lem:bounded-estimates}
Suppose $\alpha>1$ and $x(t)\le U<\infty$. Then
\begin{equation}\label{eq:bounded-integrals}
 \int_1^\infty x'\,dt<\infty,\qquad
 \int_1^\infty tF\,dt<\infty,\qquad
 \int_1^\infty t y^2\,dt<\infty,\qquad
 \int_1^\infty |yy'|\,dt<\infty,\qquad
 \int_1^\infty te(t)\,dt<\infty.
\end{equation}
Moreover, there is a constant $C$ such that
\begin{equation}\label{eq:J-vs-e}
 |y(t)y'(t)|\le C e(t)\qquad(t\ge1).
\end{equation}
\end{lemma}

\begin{proof}
The first relation follows from boundedness and the fact that $x(t)$ is nondecreasing.
Since $N=x+F\le U+E_0$, \eqref{eq:basic-comparisons} gives
\[
 A\ge\frac{p-1}{U+E_0}F.
\]
Therefore Lemma \ref{lem:displacement} implies $\int_1^\infty tF<\infty$. Recall that for $p\le2$, 
$N^2\ge x^2+y^2$. Hence
\begin{equation}\label{eq:y2-vs-F}
 y^2\le N^2-x^2=F(N+x)\le2(U+E_0)F.
\end{equation}
This proves $\int_1^\infty t y^2<\infty$. Next, integrating the energy dissipation identity
\eqref{eq:energy} over $[1,T]$ and letting $T\to\infty$,
we obtain
\[
 \int_1^\infty\frac{y'(t)^2}{t}\,dt
 \leq\frac{E(1)}{\alpha}<\infty.
\]
Next, by weighted Cauchy--Schwarz we have
\[
 \int_1^\infty |yy'|\,dt
 \le
 \left(\int_1^\infty t y^2\,dt\right)^{1/2}
 \left(\int_1^\infty\frac{y'^2}{t}\,dt\right)^{1/2}
 <\infty.
\]
Next, recall from \eqref{eq:transverse-energy} that
\[
 e'=-\frac{\alpha}{t}y'^2-Ax'.
\]

On the other hand, differentiating $yy'$ and using
\eqref{eq:coordinates}, we obtain
\[
 (yy')'=y'^2+yy''
    =y'^2-\frac{\alpha}{t}yy'-yG
    =y'^2-\frac{\alpha}{t}yy'-\rho_p(\sigma) F,
\]
where the last equality follows from \eqref{eq:rho-comparisons}. Above can be written as
\[
 (yy')'=2e-(2+\rho_p(\sigma))F-\frac{\alpha}{t}yy'.
\]
Multiplying by $t$ and integrating gives, for $T>1$,
\begin{equation}\label{eq:virial}
 2\int_1^T t e(t)\,dt
 =
 \int_1^T t(2+\rho_p(\sigma(t)))F(t)\,dt
 +[ty(t)y'(t)]_1^T
 +(\alpha-1)\int_1^T y(t)y'(t)\,dt.
\end{equation}
Since $yy'\in L^1(1,\infty)$, there exists a sequence
$T_n\to\infty$ such that
\[
 T_n|y(T_n)y'(T_n)|\longrightarrow0.
\]
For otherwise $\liminf_{t\to\infty}t|y(t)y'(t)|>0$,
which would force $\int_1^\infty|y(t)y'(t)|\,dt=\infty$
by comparison with $1/t$. Along this sequence, the right-hand side of \eqref{eq:virial}
is bounded: $\rho_p(\sigma(t))\le p$, $\int_1^\infty tF<\infty$,
and $\int_1^\infty|yy'|<\infty$.
Because the left-hand side is nonnegative and nondecreasing
in its upper limit, we conclude that
\begin{equation}\label{eq:te-integrable}
 \int_1^\infty t e(t)\,dt<\infty.
\end{equation}
Finally, \eqref{eq:y2-vs-F} and $y'^2\le2e$ give
\[
 |yy'|\le\sqrt{2(U+E_0)F}\sqrt{2e}
 \le2\sqrt {U+E_0}\,e,
\]
so one may take $C=2\sqrt {U+E_0}$.
\end{proof}

\section{Proof of the Main Theorem}
\label{sec:escape}
In this section we complete the proof of Theorem \ref{thm:main}.
\begin{proof}[Proof of Theorem \ref{thm:main}]
\medskip
\noindent\textbf{Escape at and below the critical damping
($0<\alpha\leq 1+2/p$).} First, let $0<\alpha\le1$. Recall that $A(t):=-\partial_x f_p(X(t))=1-(\frac{x(t)}{N(t)})^{p-1}$. Since $y(0)=1$, $A(0)>0$.
By continuity there is $t_1>0$ such that
\[
 m:=\int_0^{t_1}s^\alpha A(s)\,ds>0.
\]
Therefore, for $t\ge t_1$,
\[
 x'(t)=t^{-\alpha}\int_0^t s^\alpha A(s)\,ds
 \ge m t^{-\alpha}.
\]
The integral of $t^{-\alpha}$ diverges, so $x(t)\to+\infty$. Now assume
\begin{equation}\label{eq:subcritical-range}
 1<\alpha\le1+\frac2p.
\end{equation}
Suppose, for a contradiction, that $x$ is bounded.
By Lemma~\ref{lem:bounded-estimates},
\[
 \int_1^\infty te(t)\,dt<\infty.
\]
We will obtain a lower bound for $e$ that is incompatible
with this integrability when $\alpha\le 1+2/p$. Set
\[
 \lambda=\frac{2\alpha}{p+2},\qquad
 \kappa=\frac{2\alpha p}{p+2}=p\lambda,\qquad
 h=e+\frac{\lambda}{t}yy'.
\]
For related energy-based arguments, see
\cite{SuBoydCandes2016,AujolDossalRondepierre2019,MortezaWright2026}. By Lemma \ref{lem:unique} we know $e>0$ and by Lemma \ref{lem:bounded-estimates} we know $|yy'|\le C e$, there is $T\ge1$ such that
\begin{equation}\label{eq:h-comparable}
 \frac12e(t)\le h(t)\le\frac32e(t)
 \qquad(t\ge T).
\end{equation}
Above gives
\begin{align}
 h'+\frac{\kappa}{t}h
 &=
 \frac{\lambda(p-\rho_p(\sigma))}{t}F
 +\frac{\lambda(\kappa-\alpha-1)}{t^2}yy'
 -Ax'.
 \label{eq:h-identity}
\end{align}
Indeed, the coefficient of $y'^2/t$ cancels because
\[
 -\alpha+\lambda+\frac{\kappa}{2}=0.
\]

The first term on the right-hand side of \eqref{eq:h-identity}
is nonnegative, since $\rho_p(\sigma)\le p$.
Using $A\le F/x\le e/2$, $x'\ge0$,
$|yy'|\le C e$, and \eqref{eq:h-comparable}, we obtain constants
$C_1,C_2\ge0$ such that
\begin{equation}\label{eq:h-lower-differential}
 h'(t)\ge-
 \left(\frac{\kappa}{t}+\frac{C_1}{t^2}+C_2x'(t)\right)h(t)
 \qquad(t\ge T).
\end{equation}
Both $t^{-2}$ and $x'$ are integrable on $[T,\infty)$.
Integration of \eqref{eq:h-lower-differential} yields
\begin{align*}
 h(t)
 &\ge h(T)\left(\frac Tt\right)^\kappa
 \exp\left(
  -C_1\int_T^t s^{-2}\,ds
  -C_2\int_T^t x'(s)\,ds
 \right)\\
 &\ge c_0 t^{-\kappa}
\end{align*}
for some $c_0>0$.
Consequently, by \eqref{eq:h-comparable},
\begin{equation}\label{eq:e-lower}
 e(t)\ge c_1t^{-\kappa}\qquad(t\ge T)
\end{equation}
for some $c_1>0$. 
However, \eqref{eq:subcritical-range} is equivalent to $\kappa\le2$.
The lower bound \eqref{eq:e-lower} then implies
\[
 \int_T^\infty t e(t)\,dt
 \ge c_1\int_T^\infty t^{1-\kappa}\,dt
 =\infty.
\]
This contradicts Lemma \ref{lem:bounded-estimates}.
Thus $x$ is unbounded. Since it is nondecreasing,
$x(t)\to+\infty$.
\\
\medskip
\noindent\textbf{Convergence above the critical damping
($\alpha>1+2/p$).}
%\paragraph{Convergence above the critical damping}
Assume
\[
 \alpha>1+\frac2p,
\]
and define the nonnegative quantity
\begin{equation}\label{eq:H}
 H(t)=t^2F(t)+\frac12t^2x'(t)^2
       +\frac12\bigl(ty'(t)+(\alpha-1)\,y(t)\bigr)^2.
\end{equation}
We have
\[
 \frac{d}{dt}(ty'+(\alpha-1)y)
 =ty''+\alpha y'
 =-tG.
\]
Combining this with $F'=-Ax'+Gy'$ and
$x''=A-\alpha x'/t$ gives
\begin{align}
 H'
 &=2tF-(\alpha-1)tx'^2-(\alpha-1)tyG \notag\\
 &=tF\bigl(2-(\alpha-1)\rho_p(\sigma)\bigr)-(\alpha-1)tx'^2.
 \label{eq:H-identity}
\end{align}
Suppose that $x$ were unbounded. By monotonicity, $x(t)\to\infty$.
The uniform bound $F\le E_0$ implies
\[
 \sigma=\frac{x}{x+F}\longrightarrow1,
 \qquad
 \rho_p(\sigma)\longrightarrow p.
\]
Since $(\alpha-1)p>2$, there are $\delta>0$ and $T>0$ such that
\[
 H'(t)\le-\delta\,tF(t)-(\alpha-1)tx'(t)^2
 \qquad(t\ge T).
\]
Integrating and using $H\ge0$ yields
\[
 \int_T^\infty tF(t)\,dt<\infty.
\]
Since $A\le F/x\le F/2$, it follows that
\[
 \int_0^\infty tA(t)\,dt<\infty.
\]
Lemma~\ref{lem:displacement} now forces $x_\infty<\infty$,
contradicting the assumed unboundedness. Thus $x(t)\to U_{\alpha,p}<\infty$.
Lemma~\ref{lem:bounded-estimates} gives
$\int_1^\infty t y(t)^2\,dt<\infty$, hence
$y\in L^2(1,\infty)$. Next recall by \eqref{eq:energy-bounds} $y'$ is uniformly bounded, so $y$ is
uniformly continuous. This forces $y(t)\to0$ because, if $|y(t_n)|\ge\varepsilon>0$ along a sequence
$t_n\to\infty$, boundedness of $y'$ supplies intervals of a
fixed positive length around the $t_n$ on which
$|y|\ge\varepsilon/2$.
A disjoint subsequence of these intervals contradicts
$y\in L^2(1,\infty)$.
Therefore
\[
 X(t)\longrightarrow(U_{\alpha,p},0)\in\argmin f_p.
\]
\medskip
\noindent\textbf{Convergence of the objective values.}
Convergence of the objective values follows from the classical
result of Attouch, Chbani, and Riahi
\cite[Theorem~2.1]{AttouchChbaniRiahi2019}. In fact,
for every $\alpha>0$, we have
\[
    0\le f_p(X(t))-\min f_p
    =O\left(t^{-\min\{2\alpha/3,2\}}\right).
\]
Note that their Lyapunov argument does not require Lipschitz
continuity of the gradient once a global classical solution
has been established, and hence applies to our setting.

This completes the proof of Theorem~\ref{thm:main}.
\end{proof}

\bibliography{refs}
\bibliographystyle{plain}
\end{document}